\documentclass[reqno,12pt,twoside]{article}
\usepackage{fullpage}
\usepackage{amssymb}
\usepackage{amsmath}
\usepackage{amsthm}
\IfFileExists{needspace.sty}{%
  \usepackage{needspace}
}{%
  \newcommand{\Needspace}[1]{%
    \par\begingroup
    \dimen0=#1\relax
    \dimen2=\pagegoal\relax
    \advance\dimen2 by -\pagetotal
    \ifdim\dimen0>\dimen2\newpage\fi
    \endgroup
  }
}
\usepackage[hidelinks]{hyperref}
\hypersetup{
  pdftitle={On some properties of minimal asymptotic bases of order h},
  pdfauthor={Shi-Qiang Chen, Yuchen Ding, Yu Zhang},
  pdfsubject={Nathanson's Problem 9 and the counting error of minimal asymptotic bases}
}
\numberwithin{equation}{section}
\allowdisplaybreaks[2]
\newtheorem{theorem}{Theorem}
\newtheorem{lemma}{Lemma}
\newtheorem{remark}{Remark}
\theoremstyle{definition}
\newtheorem*{problem}{Nathanson's Problem}
\newtheorem{background}{Theorem}

\theoremstyle{plain}
\newcommand{\N}{\mathbb N}
\newcommand{\Z}{\mathbb Z}
\newcommand{\T}{\mathbb T}
\newcommand{\dl}{\underline d}
\newcommand{\latinfont}{\rmfamily}
\newcommand{\Erdos}{Erd\H{o}s}

\begin{document}
\title{\Large On some properties of minimal asymptotic bases of order $h$}
\author{\large Shi-Qiang Chen \qquad Yuchen Ding \qquad Yu Zhang\thanks{Corresponding author.}}
\date{}
\maketitle

{\bf Abstract.}
Let $h\ge2$ be an integer. We call a set $A\subseteq\{0,1,2,\ldots\}$
an asymptotic basis of order $h$ if every sufficiently large integer can be
expressed as the sum of $h$ elements of $A$, with repetitions allowed.
Such a basis is minimal if, for every $a\in A$, the set $A\setminus\{a\}$
is no longer an asymptotic basis of order $h$. Write $A(x)=|A\cap[0,x]|$.
In this paper, we prove that, for every integer $h\ge3$, there is no minimal
asymptotic basis $A$ of order $h$ satisfying $A(x)=x/h+O(1)$.
This gives a negative answer to a problem posed by Nathanson in 1989
for $h\ge3$. We also show that, for every integer $h\ge3$ and every given positive function
$\omega(x)\to\infty$, there exists a minimal asymptotic basis $A_\omega$
of order $h$ such that $A_\omega(x)\sim x/h$ and
$|A_\omega(x)-x/h|\le\omega(x)$ for all sufficiently large $x$.
The condition $\omega(x)\to\infty$ is best possible in the sense that it
cannot in general be replaced by $\limsup_{x\to\infty}\omega(x)=\infty$.



\section{Introduction}

Let $\N=\{0,1,2,\ldots\}$ and let $\Z$ denote the set of all integers.
For $E\subseteq\N$ and a positive integer $k$, define
\[
 kE=\{e_1+\cdots+e_k:e_1,\ldots,e_k\in E\},\qquad 0E=\{0\}.
\]
Here repetitions are allowed. Let $h\ge2$ be an integer.
We call $A\subseteq\N$ an asymptotic basis of order $h$ if $|\N\setminus hA|<\infty$. Such a basis is minimal if, for every $a\in A$,
\[
 |\N\setminus h(A\setminus\{a\})|=\infty.
\]
For a real number $x\ge0$, write
\[
 E(x)=|E\cap[0,x]|,\qquad
 \dl(E)=\liminf_{x\to\infty}\frac{E(x)}x.
\]
We call $E(x)$ the counting function of $E$ and $\dl(E)$ the lower
asymptotic density of $E$. If the limit exists, then
\[
 d(E)=\lim_{x\to\infty}\frac{E(x)}x
\]
is called the asymptotic density of $E$.

H\"artter \cite{H56} proved that minimal asymptotic bases of
order $h$ exist for every integer $h\ge2$.
For other results related to asymptotic bases, see
\cite{C15,DG,E57,EF,ET,HHP,P24,P08,V00}.

In 1988, \Erdos\ and Nathanson \cite{EN} proved the following result.

\begin{background}\label{bg1}
For every integer $h\ge2$, there exists a minimal asymptotic basis $A$ of
order $h$ such that
\[
 d(A)=\frac1h,
 \qquad A(x)=\frac{x}{h}+o(x).
\]
\end{background}

In 1989, Nathanson and S\'ark\"ozy \cite{NS} proved that the following
upper bound holds for every minimal asymptotic basis.

\begin{background}\label{bg2}
Let $h\ge2$, and let $A$ be a minimal asymptotic basis of order $h$. Then
\[
 \dl(A)\le\frac1h.
\]
\end{background}

By Theorems~\ref{bg1} and~\ref{bg2}, $1/h$ is the best possible
upper bound for the lower asymptotic density of a minimal asymptotic basis
of order $h$. An important question is whether the error term $o(x)$ in
Theorem~\ref{bg1} can be replaced by $O(1)$. This asks whether minimality
is compatible with a counting error bounded independently of $x$ at the
largest possible density.

\Needspace{8\baselineskip}
In 1989, Nathanson \cite[Problem~9]{Nathanson} posed the following problem.

\begin{problem}
Let $h\ge2$ be an integer. Does there exist a minimal asymptotic basis
$A\subseteq\N$ of order $h$ satisfying
\begin{equation}\label{eq1}
 A(x)=\frac{x}{h}+O(1)?
\end{equation}
\end{problem}

In 2010, Ja\'nczak and Schoen \cite{JS} solved the case of order two by
proving the following result.

\begin{background}\label{bg3}
There exists a minimal asymptotic basis $A$ of order two such that
\[
 A(x)=\frac{x}{2}+O(1).
\]
\end{background}

\Needspace{7\baselineskip}
In this paper, we solve Nathanson's problem for $h\ge3$ by giving a negative
answer. We prove the following theorem.

\begin{theorem}\label{thm1}
Let $h\ge3$ be an integer. There is no minimal asymptotic basis
$A\subseteq\N$ of order $h$ satisfying
\begin{equation}\label{eq2}
 A(x)=\frac{x}{h}+O(1).
\end{equation}
\end{theorem}

By Theorems~\ref{bg3} and~\ref{thm1}, for an integer $h\ge2$, a minimal
asymptotic basis of order $h$ satisfying \eqref{eq1} exists if and
only if $h=2$. Using the counting estimates in the
\Erdos--Nathanson construction, we obtain the following theorem.

\begin{theorem}\label{thm2}
Let $h\ge3$ be an integer, and let $\omega:[0,\infty)\to(0,\infty)$ satisfy
$\omega(x)\to\infty$. Then there exists a minimal asymptotic basis
$A_\omega$ of order $h$ such that $A_\omega(x)\sim x/h$ and $|A_\omega(x)-x/h|\le\omega(x)$ for all sufficiently large $x$.
\end{theorem}

\begin{remark}
The hypothesis $\omega(x)\to\infty$ in Theorem~\ref{thm2}
cannot in general be replaced by
$\limsup_{x\to\infty}\omega(x)=\infty$.
Indeed, let
\[
 \omega(x)=
 \begin{cases}
  1,&\lfloor x\rfloor\text{ is even},\\
  \lfloor x\rfloor+1,&\lfloor x\rfloor\text{ is odd}
 \end{cases}
 \qquad(x\ge0).
\]
Then $\omega(x)\ge1$, and
\[
 \omega(2k)=1,\qquad \omega(2k+1)=2k+2
 \qquad(k\in\N).
\]
Hence
\[
 \limsup_{x\to\infty}\omega(x)
 =\limsup_{n\to\infty}\omega(n)=\infty.
\]
Suppose that a minimal asymptotic basis $A$ of order $h\ge3$ satisfies
\[
 \left|A(n)-\frac nh\right|\le\omega(n)
 \qquad\text{for all sufficiently large integers }n.
\]
Then $|A(2k)-2k/h|\le1$ for all sufficiently large $k$.
For a sufficiently large real number $x$, let $k=\lfloor x/2\rfloor$.
We have
\[
 0\le A(x)-A(2k)\le1,\qquad 0\le x-2k<2.
\]
Thus
\[
 \begin{aligned}
 \left|A(x)-\frac xh\right|
 &\le\left|A(2k)-\frac{2k}{h}\right|
      +A(x)-A(2k)+\frac{x-2k}{h}\\
 &\le2+\frac2h.
 \end{aligned}
\]
This contradicts Theorem~\ref{thm1}.
\end{remark}

For an integer $q\ge1$, write
\[
 R_q(E)=\{e+q\Z:e\in E\}\subseteq\Z/q\Z.
\]
We write $1_E$ for the indicator function of $E$.
For a finite interval $I$ of integers, $|I|$ denotes the number of integers in $I$.

\section{Lemmas}

\begin{lemma}\label{lem1}
Let $U,D,V\subseteq\N$ satisfy
\[
 D\subseteq U,\qquad U\cap V=\varnothing,\qquad
 W=(U\setminus D)\cup V.
\]
For every finite interval of integers $I\subseteq\N$ and every real number $x\ge0$, we have
\begin{equation}\label{eq4}
 |W\cap I|=|U\cap I|-|D\cap I|+|V\cap I|,
\end{equation}
\begin{equation}\label{eq5}
 W(x)=U(x)-D(x)+V(x).
\end{equation}
If $\alpha\ge0$ and $U(x)=\alpha x+O(1)$, then there exists a constant $C>0$ such that
\begin{equation}\label{eq6}
 \bigl||U\cap I|-\alpha|I|\bigr|\le C
 \qquad(I\subseteq\N\text{ is a finite interval of integers}).
\end{equation}
\end{lemma}

\begin{proof}
Since $D\subseteq U$ and $U\cap V=\varnothing$, we have
\[
 1_W(n)=1_U(n)-1_D(n)+1_V(n)\qquad(n\in\N).
\]
Thus
\begin{align*}
 |W\cap I|
 &=\sum_{n\in I}1_W(n)\\
 &=\sum_{n\in I}1_U(n)-\sum_{n\in I}1_D(n)
   +\sum_{n\in I}1_V(n)\\
 &=|U\cap I|-|D\cap I|+|V\cap I|.
\end{align*}
Taking $I=[0,\lfloor x\rfloor]\cap\N$, we obtain
\eqref{eq5}.

If $U(x)=\alpha x+O(1)$, then we may take $M>0$ such that
\[
 |U(x)-\alpha x|\le M\qquad(x\ge0).
\]
For integers $1\le u\le v$, we have
\begin{align*}
 &\bigl||U\cap[u,v]|-\alpha(v-u+1)\bigr|\\
 &\quad=\bigl|(U(v)-\alpha v)
              -(U(u-1)-\alpha(u-1))\bigr|\\
 &\quad\le |U(v)-\alpha v|+|U(u-1)-\alpha(u-1)|
 \le2M.
\end{align*}
If $u=0$, then
\[
 \bigl||U\cap[0,v]|-\alpha(v+1)\bigr|
 =|U(v)-\alpha v-\alpha|\le M+\alpha.
\]
Taking $C=2M+\alpha$, we obtain \eqref{eq6}.
This completes the proof of Lemma~\ref{lem1}.
\end{proof}

\section{Proof of Theorem 1}

\begin{lemma}\label{lem2}
Let $h\ge2$, and let $A\subseteq\N$ be a minimal asymptotic basis of order $h$.
Then for every $u\in\N$ and every positive integer $t$, we have
\[
  u+t\N\nsubseteq A.
\]
\end{lemma}

\begin{proof}
Suppose that $u+t\N\subseteq A$. Let $B=A\setminus\{u\}$.
For each $r\in R_t(A)$, take
\[
  c_r\in B,\qquad c_r\equiv r\pmod t,
  \qquad C=\max_{r\in R_t(A)}c_r.
\]
If $r\equiv u\pmod t$, we may take $c_r=u+t$.
For every sufficiently large $n$, we have
\[
  n\in hA,\qquad n>(h-1)C+u.
\]
If $n\notin hB$, then we may write
\[
  n=u+a_2+\cdots+a_h,
  \qquad a_2,\ldots,a_h\in A.
\]
Take $r_j\equiv a_j\pmod t$, and let
$b=n-\sum_{j=2}^h c_{r_j}$. Thus
\begin{align*}
  b&\ge n-(h-1)C>u,\\
  b&\equiv n-\sum_{j=2}^h a_j\equiv u\pmod t,\\
  b&\in(u+t\N)\setminus\{u\}\subseteq B,\\
  n&=b+c_{r_2}+\cdots+c_{r_h}\in hB.
\end{align*}
Thus $hB$ contains all sufficiently large integers, contrary to the minimality of $A$.
This completes the proof of Lemma~\ref{lem2}.
\end{proof}

\begin{lemma}\label{lem3}
Let $h\ge3$, and let $A\subseteq\N$ be a minimal asymptotic basis of order $h$.
If $A(x)=x/h+O(1)$, then for every integer $q\ge2$, we have
\[
  |R_q(A)|>\frac qh+1.
\]
\end{lemma}

\begin{proof}
By $A(x)=x/h+O(1)$ and Lemma~\ref{lem1}, we may take a constant $C>0$ such that
\begin{equation}\label{eq7}
  \left||A\cap I|-\frac{|I|}{h}\right|\le C
  \qquad(I\subseteq\N\text{ is a finite interval of integers}).
\end{equation}
Fix $q\ge2$. Suppose that
\[
  S=R_q(A),\qquad s=|S|\le\frac qh+1,
  \qquad\delta=s-\frac qh.
\]
Use $0,1,\ldots,q-1$ as representatives of the residue classes modulo $q$, and put
\[
  P_i=\{k\in\N:qk+i\in A\}\quad(i\in S),
  \qquad I_M=[0,M]\cap\N\quad(M\in\N).
\]
Since $A$ is an asymptotic basis,
\[
  hS=\Z/q\Z,\qquad s\ge2.
\]
For integers $0\le u\le v$, let $I=[u,v]\cap\N$. Then
\begin{align*}
  \sum_{i\in S}|P_i\cap I|
    &=|A\cap[qu,q(v+1)-1]|\\
    &=\frac qh|I|+O(1),\\
  \sum_{i\in S}|I\setminus P_i|
    &=s|I|-\sum_{i\in S}|P_i\cap I|
      =\delta|I|+O(1).
\end{align*}
Since all the counts are nonnegative, we have $\delta\ge0$.
Thus there exists a constant $C_q>0$, independent of $I$, such that
\begin{equation}\label{eq8}
  \left|\sum_{i\in S}|I\setminus P_i|-\delta|I|\right|\le C_q,
  \qquad0\le\delta\le1.
\end{equation}

If some $P_i$ is finite, then
\begin{align*}
  0\le\sum_{j\in S\setminus\{i\}}|I_M\setminus P_j|
   &=\delta(M+1)-|I_M\setminus P_i|+O(1)\\
   &=(\delta-1)(M+1)+O(1).
\end{align*}
Thus $\delta=1$ and
\[
  \sum_{j\in S\setminus\{i\}}|I_M\setminus P_j|=O(1).
\]
Take $j\in S\setminus\{i\}$. Then there exists $M_0\in\N$ such that
\[
  [M_0,\infty)\cap\N\subseteq P_j,
  \qquad qM_0+j+q\N\subseteq A,
\]
contrary to Lemma~\ref{lem2}. Thus every $P_i$ is infinite.

Fix $a\in A$, and let
\[
  B=A\setminus\{a\},\qquad
  P_i'=\{k\in\N:qk+i\in B\},\qquad
  P_i'(M)=|P_i'\cap I_M|.
\]
Deleting $a$ increases the count in \eqref{eq8} by at most $1$.
After increasing $C_q$, for distinct $i,j\in S$ we have
\begin{equation}\label{eq9}
\begin{aligned}
  P_i'(M)+P_j'(M)
   &=2(M+1)-|I_M\setminus P_i'|-|I_M\setminus P_j'|\\
   &\ge2(M+1)-\sum_{r\in S}|I_M\setminus P_r'|\\
   &\ge(2-\delta)(M+1)-C_q\\
   &\ge M+1-C_q.
\end{aligned}
\end{equation}
Here $C_q$ is independent of $a,M$.

By the minimality of $A$, we may take $v\in\{0,\ldots,q-1\}$ such that
\[
  \mathcal M=\{M\in\N:qM+v\notin hB\},
  \qquad |\mathcal M|=\infty.
\]
Since $hS=\Z/q\Z$, we may write
\[
  r_1+\cdots+r_h\equiv v\pmod q,
  \qquad r_1,\ldots,r_h\in S.
\]
For any such representation, let
\[
  \kappa=\frac{r_1+\cdots+r_h-v}{q}
  \in\{0,1,\ldots,h-1\}.
\]
Fix $p_\ell\in P_{r_\ell}'$, $3\le\ell\le h$.
Since $h\ge3$ and $|P_{r_3}'|=\infty$, we may take
\[
  p_3^*\in P_{r_3}',\qquad p_3^*>p_3,
  \qquad u=\kappa+\sum_{\ell=3}^h p_\ell,
  \qquad w=u+p_3^*-p_3.
\]
Thus $0\le u<w$, and $u,w$ are independent of $M$.
Since $qM+v\notin hB$, we have
\begin{equation}\label{eq10}
  M-u,M-w\notin P_{r_1}'+P_{r_2}'
  \qquad(M\in\mathcal M).
\end{equation}

If some representation contains distinct residue classes, we may reorder its terms so that $r_1=i\ne j=r_2$.
Let
\[
  P=P_i',\qquad Q=P_j',\qquad
  D_M=|((P+w)\setminus(P+u))\cap I_M|.
\]
By \eqref{eq10}, we have
\[
  \bigl(((P+u)\cup(P+w))\cap I_M\bigr)
  \cap\bigl(M-(Q\cap I_M)\bigr)=\varnothing.
\]
Hence, for $M\in\mathcal M$ and $M\ge w$,
\begin{align*}
  M+1
   &\ge Q(M)+|((P+u)\cup(P+w))\cap I_M|\\
   &=Q(M)+P(M-u)+D_M\\
   &\ge Q(M)+P(M)-u+D_M\\
   &\ge M+1-C_q-u+D_M.
\end{align*}
Thus
\[
  D_M\le C_q+u\qquad(M\in\mathcal M,\ M\ge w).
\]
Since $D_M$ is nondecreasing and $\mathcal M$ is infinite,
\[
  |(P+w)\setminus(P+u)|<\infty,
  \qquad |(P+w-u)\setminus P|<\infty.
\]
Let $d=w-u$ and $F=(P+d)\setminus P$, and take
$p\in P$ such that $p>\max(F\cup\{0\})$.
If $p+nd\in P$, then
\[
  p+(n+1)d\in P+d,\qquad
  p+(n+1)d\notin F,\qquad
  p+(n+1)d\in P.
\]
By induction, we obtain
\begin{equation}\label{eq11}
  p+d\N\subseteq P,
  \qquad qp+i+qd\N\subseteq A,
\end{equation}
contrary to Lemma~\ref{lem2}.

If there exist $i\ne j$ such that $v\equiv hi\equiv hj\pmod q$,
apply \eqref{eq10} to the representation $(i,\ldots,i)$.
For the representation $(j,\ldots,j)$, fix the remaining $h-2$ terms. Thus we may take fixed integers
$0\le u<w$ and $z\ge0$ such that
\[
  M-u,M-w\notin P_i'+P_i',
  \qquad M-z\notin P_j'+P_j'
  \qquad(M\in\mathcal M).
\]
Again put $P=P_i'$ and $Q=P_j'$, and define $D_M$ as above.
For $M\in\mathcal M$ and $M\ge\max\{w,z\}$, we have
\begin{align*}
  P(M-u)+D_M+P(M)&\le M+1,\\
  Q(M-z)+Q(M)&\le M+1,\\
  2P(M)+D_M&\le M+1+u,\\
  2Q(M)&\le M+1+z.
\end{align*}
By \eqref{eq9},
\begin{align*}
  D_M
   &\le2M+2+u+z-2(P(M)+Q(M))\\
   &\le2C_q+u+z.
\end{align*}
Hence $|(P+w-u)\setminus P|<\infty$.
By the induction used to obtain \eqref{eq11},
$A$ contains an infinite arithmetic progression, again contrary to Lemma~\ref{lem2}.

Thus there exists a unique $i\in S$ such that
\begin{equation}\label{eq12}
  \left\{(r_1,\ldots,r_h)\in S^h:
     \sum_{\ell=1}^h r_\ell\equiv v\pmod q\right\}
  =\{(i,\ldots,i)\}.
\end{equation}
For every sufficiently large $M\in\mathcal M$,
\[
  qM+v\in hA\setminus h(A\setminus\{a\}).
\]
Every representation of this integer uses $a$. By \eqref{eq12}, we have
$a\equiv i\pmod q$.

First suppose that $\delta=1$. For $1\le k\le h$, if $r_1,\ldots,r_k\in S$ and
$\sum_{\ell=1}^k r_\ell\equiv ki\pmod q$, then
\[
  \sum_{\ell=1}^k r_\ell+(h-k)i\equiv hi\equiv v\pmod q.
\]
By \eqref{eq12}, we have
$r_1=\cdots=r_k=i$. Thus $ki$ has a unique representation in $(k-1)S+S$.
By the Kemperman--Scherk unique representation theorem \cite[Theorem~3.2]{KS},
\begin{align*}
  |kS|&\ge|(k-1)S|+|S|-1\qquad(2\le k\le h),\\
  q=|hS|&\ge h|S|-(h-1)\\
   &=h\left(\frac qh+1\right)-(h-1)=q+1,
\end{align*}
a contradiction.

Now suppose that $0\le\delta<1$.
Fix $i\in S$ and $p\in P_i$, and let $a=qp+i$.
Apply the preceding argument to this $a$. By \eqref{eq12}
and $a\equiv i\pmod q$, we have
\[
  \left\{(r_1,\ldots,r_h)\in S^h:
     \sum_{\ell=1}^h r_\ell\equiv hi\pmod q\right\}
  =\{(i,\ldots,i)\}.
\]
Thus
\begin{align*}
  hA\cap(hi+q\N)&=hi+q(hP_i),\\
  h(A\setminus\{a\})\cap(hi+q\N)
   &=hi+q\bigl(h(P_i\setminus\{p\})\bigr).
\end{align*}
Since $A$ is an asymptotic basis,
\[
  |\N\setminus hP_i|<\infty.
\]
Let $v_i=hi-q\lfloor hi/q\rfloor$.
For this element $a$, choose integers $M_\ell\ge\lfloor hi/q\rfloor$
such that $M_\ell\to\infty$ and
\begin{align*}
  qM_\ell+v_i
   &=hi+q\left(M_\ell-\left\lfloor\frac{hi}{q}\right\rfloor\right)
     \notin h(A\setminus\{a\}),\\
  M_\ell-\left\lfloor\frac{hi}{q}\right\rfloor
   &\notin h(P_i\setminus\{p\}),\\
  M_\ell-\left\lfloor\frac{hi}{q}\right\rfloor
   &\longrightarrow\infty.
\end{align*}
Thus
\[
  |\N\setminus h(P_i\setminus\{p\})|=\infty
  \qquad(p\in P_i).
\]
Hence $P_i$ is a minimal asymptotic basis of order $h$.

By \eqref{eq8},
\begin{equation}\label{eq13}
\begin{aligned}
  |P_i\cap I|
   &=|I|-|I\setminus P_i|\\
   &\ge|I|-\sum_{j\in S}|I\setminus P_j|\\
   &\ge(1-\delta)|I|-C_q.
\end{aligned}
\end{equation}
Fix $p\in P_i$, and let $P'=P_i\setminus\{p\}$.
Take a positive integer $L$ such that $(1-\delta)L>C_q+1$. Then
\[
  |P'\cap I|\ge(1-\delta)L-C_q-1>0
  \qquad(|I|=L).
\]
If $P_i$ contains arbitrarily long intervals of integers, we may take an interval $J_0\subseteq P_i$ such that
$|J_0|=2L+1$. Thus there exists an interval
\[
  J=[u,u+L-1]\cap\N\subseteq J_0\setminus\{p\}\subseteq P'.
\]
For $n\ge u+L-1$, we have
\[
  n-J\subseteq\N,\qquad |n-J|=L,
  \qquad(n-J)\cap P'\ne\varnothing.
\]
Thus
\[
  n\in P'+J\subseteq2P'
  \qquad(n\ge u+L-1).
\]
Fix $c\in P'$. For every sufficiently large $n$,
\[
  n-(h-2)c\in2P',\qquad n\in hP',
\]
contrary to the minimality of $P_i$.

Thus for every $i\in S$, there exists a positive integer $L_i$ such that
\[
  I\cap(\N\setminus P_i)\ne\varnothing\qquad(|I|=L_i).
\]
Fix $i\in S$, and take $j\in S\setminus\{i\}$. Thus
\[
  |I_M\setminus P_j|
  \ge\left\lfloor\frac{M+1}{L_j}\right\rfloor
  \ge\frac{M+1}{L_j}-1.
\]
By \eqref{eq8},
\begin{align*}
  |I_M\setminus P_i|
   &\le\delta(M+1)+C_q-|I_M\setminus P_j|\\
   &\le\left(\delta-\frac1{L_j}\right)(M+1)+C_q+1,\\
  |P_i\cap I_M|
   &\ge\left(1-\delta+\frac1{L_j}\right)(M+1)-C_q-1.
\end{align*}
Also,
\[
  h\delta=hs-q\in\{0,1,\ldots,h-1\},
  \qquad1-\delta\ge\frac1h.
\]
Thus
\[
  \dl(P_i)\ge1-\delta+\frac1{L_j}
  \ge\frac1h+\frac1{L_j}>\frac1h,
\]
contrary to the upper bound of Nathanson and S\'ark\"ozy~\cite[Theorem~3]{NS}
for the lower asymptotic density of a minimal asymptotic basis of order $h$.
This completes the proof of Lemma~\ref{lem3}.
\end{proof}

\begin{lemma}\label{lem4}
Let $A\subseteq\N$, and suppose that there exists $L\in\N$ such that
\[
  [n,n+L]\cap A\ne\varnothing\qquad(n\in\N).
\]
Then there exists $a\in A$ such that for every integer $q\ge2$,
\[
  R_q(A\setminus\{a\})=R_q(A).
\]
\end{lemma}

\begin{proof}
We first prove that there exists an infinite arithmetic progression $D\subseteq\N$ such that every infinite arithmetic progression contained in $D$
meets $A$. Suppose that this is false. Let $D_0=\N$.
Given $D_j$, choose in $D_j+j$ an infinite arithmetic progression $E_j$ such that
\[
  E_j\subseteq D_j+j,\qquad E_j\cap A=\varnothing,
  \qquad D_{j+1}=E_j-j.
\]
Repeating this for $j=0,1,\ldots,L$, we obtain
\[
  D_0\supseteq D_1\supseteq\cdots\supseteq D_{L+1},
  \qquad(D_{j+1}+j)\cap A=\varnothing.
\]
Take $n\in D_{L+1}$. Then
\begin{align*}
  [n,n+L]\cap A
   &=\bigcup_{j=0}^L(\{n+j\}\cap A)\\
   &\subseteq\bigcup_{j=0}^L\bigl((D_{j+1}+j)\cap A\bigr)
     =\varnothing,
\end{align*}
a contradiction.

Write the arithmetic progression as $D=t+d\N$, and take $a\in D\cap A$.
For each $q\ge2$, let $m=\operatorname{lcm}(d,q)$. Then
\[
  a+m+m\N\subseteq D\cap(a+q\Z)\cap(a,\infty).
\]
By the choice of $D$, we may take $b\in(a+m+m\N)\cap A$. Thus
\[
  b>a,\qquad b\equiv a\pmod q,
  \qquad (A\setminus\{a\})\cap(a+q\Z)\supseteq\{b\}\ne\varnothing.
\]
The other residue classes are unchanged. Hence
$R_q(A\setminus\{a\})=R_q(A)$.
This completes the proof of Lemma~\ref{lem4}.
\end{proof}

\begin{lemma}\label{lem5}
Let $h\ge3$ and $B\subseteq\N$, and suppose that there exists a constant $C>0$ such that
\[
  \left||B\cap I|-\frac{|I|}{h}\right|\le C
  \qquad(I\subseteq\N\text{ is a finite interval of integers}).
\]
If $\N\setminus hB$ is infinite and
\[
  hR_q(B)=\Z/q\Z\qquad(q\ge2),
\]
then $\dl(2B)\le2/h$.
\end{lemma}

\begin{proof}
Let $k=h-2$. We first prove that
\begin{equation}\label{eq14}
  \dl(kB)\ge\frac kh.
\end{equation}
If $k=1$, then the interval counting assumption gives $d(B)=1/h$.
Now suppose that $k\ge2$. Suppose, for a contradiction, that
\[
  \dl(kB)<k\dl(B)=\frac kh.
\]
By Kneser's density theorem for sets of integers \cite[p.~32]{NS},
there exist positive integers $q$ and $N_q$ such that
\[
  kB\cap[N_q,\infty)
  =\{n\in\N:n\ge N_q,\ n\bmod q\in kR_q(B)\}.
\]
Since $hR_q(B)=\Z/q\Z$, for each $r\in\Z/q\Z$ we may take
\[
  t_r\in2B,\qquad r-t_r\bmod q\in kR_q(B).
\]
The same statement holds when $q=1$.
Let $N^*=N_q+\max_{r\in\Z/q\Z}t_r$.
For $n\ge N^*$, take $r\equiv n\pmod q$. Then
\begin{align*}
  n-t_r&\ge N_q,\\
  n-t_r\bmod q&\in kR_q(B),\\
  n-t_r&\in kB,\\
  n&\in t_r+kB\subseteq hB.
\end{align*}
Thus $|\N\setminus hB|<\infty$, a contradiction.
This proves \eqref{eq14}.

Take $n_j\notin hB$ such that $n_j\to\infty$, and let $I_j=[0,n_j]\cap\N$.
Then
\[
  (2B\cap I_j)\cap\bigl(n_j-(kB\cap I_j)\bigr)=\varnothing,
\]
and hence
\[
  |2B\cap I_j|+|kB\cap I_j|\le n_j+1.
\]
By \eqref{eq14},
\begin{align*}
  \dl(2B)
   &\le\limsup_{j\to\infty}\frac{|2B\cap I_j|}{n_j+1}\\
   &\le1-\liminf_{j\to\infty}\frac{|kB\cap I_j|}{n_j+1}\\
   &\le1-\dl(kB)
     \le1-\frac{h-2}{h}=\frac2h.
\end{align*}
This completes the proof of Lemma~\ref{lem5}.
\end{proof}

Write $\T=\mathbb R/\mathbb Z$. For each compact abelian group $K$ considered below,
let $m$ denote its normalized Haar measure. The inner Haar measure is defined by
\[
 m(K)=1,\qquad
 m_*(Y)=\sup\{m(C):C\subseteq Y,\ C\text{ compact}\}
 \quad(Y\subseteq K).
\]
For $p,q\in L^2(K,m)$, their convolution is the continuous function
\[
 (p*q)(z)=\int_Kp(y)q(z-y)\,dm(y).
\]
A character of $K$ is a continuous homomorphism from $K$ to the complex unit circle.

\begin{lemma}\label{lem6}
Let $0<\alpha<1/2$ and $B\subseteq\N$. Suppose that there exists a constant $C$ such that
\begin{equation}\label{eq15}
 \begin{gathered}
 \bigl||B\cap I|-\alpha|I|\bigr|\le C
 \qquad(I\subseteq\N\text{ is a finite interval of integers}),\\
 \dl(2B)\le2\alpha.
 \end{gathered}
\end{equation}
Then there exist an extreme translation-invariant mean $\nu$ on $\Z$,
a compact metrizable abelian group $K$, a homomorphism $\tau:\Z\longrightarrow K$
with dense image, and measurable functions $f,g:K\longrightarrow[0,1]$ such that
\begin{equation}\label{eq16}
 \begin{gathered}
 \nu(\N)=1,\qquad \nu(B)=\alpha,\qquad \nu(2B)\le2\alpha,\\
 \int_Kf\,dm=\alpha,\qquad \int_Kg\,dm\le2\alpha.
 \end{gathered}
\end{equation}
Here $\nu(E)=\nu(1_E)$. Let $X=\overline{\tau(B)}$. Then
\begin{equation}\label{eq17}
 f=0\quad\text{a.e. on }K\setminus X,
\end{equation}
\begin{equation}\label{eq18}
 g\ge f(\,\cdot-x)\quad\text{a.e.}\qquad(x\in X),
\end{equation}
\begin{equation}\label{eq19}
 g=1\quad\text{a.e. on }\{f*f>0\}.
\end{equation}
For every open subgroup $H\le K$, let $q=[K:H]$. Then
\begin{equation}\label{eq20}
 K/H\cong\Z/q\Z,\qquad m(X+H)=\frac{|R_q(B)|}{q}.
\end{equation}
\end{lemma}

\begin{proof}
A translation-invariant mean is a positive linear functional $\mu$ on
$\ell^\infty(\Z)$ satisfying
\[
 \mu(1)=1,\qquad \mu(v(\,\cdot+j))=\mu(v)
 \quad(v\in\ell^\infty(\Z),\ j\in\Z).
\]
The set $\mathcal M$ of all translation-invariant means is weak-star compact and convex.
Since $\dl(2B)\le2\alpha$, choose $N_i\longrightarrow\infty$ such that
\[
 \lim_{i\to\infty}\frac{|2B\cap[0,N_i]|}{N_i+1}\le2\alpha.
\]
Let
\[
 \mu_i(v)=\frac1{N_i+1}\sum_{n=0}^{N_i}v(n).
\]
Since $\mu_i$ is positive and $\mu_i(1)=1$, we have
\[
 \|\mu_i\|=1.
\]
By weak-star compactness of the unit ball of $\ell^\infty(\Z)^*$,
the sequence $(\mu_i)$ has a weak-star cluster point.
For each fixed $j\in\Z$, we have
\[
 |\mu_i(v(\,\cdot+j))-\mu_i(v)|
 \le\frac{2|j|\|v\|_\infty}{N_i+1}\longrightarrow0.
\]
Thus every weak-star cluster point $\mu_0$ satisfies
\[
 \mu_0\in\mathcal M,\qquad
 \mu_0(\N)=1,\qquad \mu_0(2B)\le2\alpha.
\]
Let
\[
 \begin{gathered}
 \mathcal M_1=\{\mu\in\mathcal M:\mu(\N)=1\},\qquad
 c_0=\min_{\mu\in\mathcal M_1}\mu(2B),\\
 \mathcal M_2=\{\mu\in\mathcal M_1:\mu(2B)=c_0\}.
 \end{gathered}
\]
Both sets are nonempty, compact and convex, and $c_0\le2\alpha$.
By the Krein--Milman theorem, choose an extreme point $\nu$ of $\mathcal M_2$.
Suppose that
\[
 \nu=t\nu_1+(1-t)\nu_2,\qquad
 0<t<1,\qquad \nu_1,\nu_2\in\mathcal M.
\]
Then
\[
 \begin{gathered}
 1=t\nu_1(\N)+(1-t)\nu_2(\N),\qquad
 0\le\nu_i(\N)\le1,\\
 \nu_1(\N)=\nu_2(\N)=1,\qquad
 \nu_1,\nu_2\in\mathcal M_1.
 \end{gathered}
\]
Hence
\[
 \begin{gathered}
 c_0=t\nu_1(2B)+(1-t)\nu_2(2B),\qquad
 \nu_i(2B)\ge c_0,\\
 \nu_1(2B)=\nu_2(2B)=c_0,\qquad
 \nu_1,\nu_2\in\mathcal M_2.
 \end{gathered}
\]
Since $\nu$ is an extreme point of $\mathcal M_2$, we have $\nu_1=\nu_2=\nu$.
Thus $\nu$ is also an extreme point of $\mathcal M$, and
\[
 \nu(\N)=1,\qquad \nu(2B)=c_0\le2\alpha.
\]
By \eqref{eq15}, for every integer $M\ge1$ and $t\in\N$,
\[
 \alpha M-C\le\sum_{j=1}^M1_B(t+j)\le\alpha M+C.
\]
Taking the mean with respect to $t$, we obtain, by $\nu(\N)=1$ and translation invariance,
\[
 \begin{gathered}
 \alpha M-C
 \le\sum_{j=1}^M\nu(1_B(\,\cdot+j))
 =M\nu(B)\le\alpha M+C,\\
 \alpha-\frac CM\le\nu(B)\le\alpha+\frac CM.
 \end{gathered}
\]
Letting $M\longrightarrow\infty$, we obtain $\nu(B)=\alpha$.

Let $b\Z$ be the Bohr compactification of $\Z$, and let
$\iota:\Z\longrightarrow b\Z$ be the canonical homomorphism with dense image.
Every character of $\Z$ extends continuously to $b\Z$.
By translation invariance and the uniqueness of Haar measure,
\[
 \nu(u\circ\iota)=\int_{b\Z}u\,dm
 \qquad(u\in C(b\Z)).
\]
For $E=B,2B$ and $u\in C(b\Z)$ with $u\ge0$, we have
\[
 0\le\nu((u\circ\iota)1_E)
 \le\nu(u\circ\iota)=\int_{b\Z}u\,dm.
\]
By the Riesz representation theorem and the Radon--Nikodym theorem, there exists
a measurable function $f_E:b\Z\longrightarrow[0,1]$ such that
\begin{equation}\label{eq21}
 \int_{b\Z}uf_E\,dm=\nu((u\circ\iota)1_E)
 \qquad(u\in C(b\Z)).
\end{equation}
This is also the function in Griesmer \cite[Lemmas~3.9--3.10]{G26}.

For $v\in L^2(b\Z,m)$ and a character $\chi$, define its Fourier coefficient by
\[
 \widehat v(\chi)=\int_{b\Z}v\,\overline\chi\,dm.
\]
By Bessel's inequality, for every positive integer $n$,
\[
 \bigl|\{\chi:|\widehat v(\chi)|\ge1/n\}\bigr|
 \le n^2\|v\|_2^2.
\]
Thus there are only countably many nonzero coefficients.
Let $\Lambda$ be the group generated by the characters corresponding to the nonzero
Fourier coefficients of $f_B,f_{2B}$. Let
\[
 H_0=\bigcap_{\chi\in\Lambda}\ker\chi,
 \qquad K=b\Z/H_0.
\]
Let $\pi:b\Z\longrightarrow K$ be the quotient map. The map
\[
 z+H_0\longmapsto(\chi(z))_{\chi\in\Lambda}
\]
embeds $K$ into a countable product of unit circles. Hence $K$ is compact
and metrizable. The image under $\pi$ of Haar probability measure on $b\Z$
is Haar probability measure on $K$. Thus
\[
 \int_{b\Z}|u(\pi(z))|^2\,dm(z)
 =\int_K|u(t)|^2\,dm(t)
 \qquad(u\in L^2(K,m)).
\]
It follows that $\{u\circ\pi:u\in L^2(K,m)\}$ is a closed subspace of
$L^2(b\Z,m)$ containing every character in $\Lambda$.
The Fourier expansions of $f_B$ and $f_{2B}$ therefore give
\[
 f_B=f\circ\pi,\qquad f_{2B}=g\circ\pi
 \quad\text{a.e.}
\]
for measurable functions $f,g:K\longrightarrow[0,1]$.
Let $\tau=\pi\circ\iota:\Z\longrightarrow K$.
By \eqref{eq21},
\begin{equation}\label{eq22}
 \int_Kuf\,dm=\nu((u\circ\tau)1_B),
\end{equation}
\begin{equation}\label{eq23}
 \int_Kug\,dm=\nu((u\circ\tau)1_{2B})
 \qquad(u\in C(K)).
\end{equation}
Taking $u=1$, we obtain
\[
 \int_Kf\,dm=\nu(B)=\alpha,
 \qquad \int_Kg\,dm=\nu(2B)\le2\alpha.
\]

Suppose that $u\in C(K)$, $u\ge0$, and
$\operatorname{supp}u\subseteq K\setminus X$. Then
\[
 \int_Kuf\,dm=\nu((u\circ\tau)1_B)=0.
\]
By regularity of the measure, $f=0$ almost everywhere on $K\setminus X$.
For $b\in B$, since $b+B\subseteq2B$, we have
\begin{align*}
 \int_Ku(z)f(z-\tau(b))\,dm(z)
 &=\int_Ku(y+\tau(b))f(y)\,dm(y)\\
 &=\nu((u(\,\cdot+\tau(b))\circ\tau)1_B)\\
 &=\nu((u\circ\tau)1_{b+B})\\
 &\le\nu((u\circ\tau)1_{2B})
 =\int_Kug\,dm
 \qquad(u\in C(K),\ u\ge0).
\end{align*}
Hence $g\ge f(\,\cdot-\tau(b))$ almost everywhere.
For $x\in X$, choose $b_j\in B$ such that $\tau(b_j)\longrightarrow x$.
Write $t_+=\max\{t,0\}$. By continuity of translations in $L^1(K,m)$,
\begin{align*}
 0&\le\int_K(f(z-x)-g(z))_+\,dm(z)\\
 &\le\|f(\,\cdot-x)-f(\,\cdot-\tau(b_j))\|_1
 \longrightarrow0.
\end{align*}
This proves \eqref{eq18}.

By Griesmer \cite[Theorem~3.3 and Definition~3.4]{G26},
$\nu$ satisfies the requirement on the second mean in Lemma~3.14(i) of that paper.
Apply that lemma with both sets equal to $B$ and both means equal to $\nu$.
The first mean is extreme, as proved above. Let $w=f*f$.
For every $z\in b\Z$, we have
\[
 \begin{aligned}
 (f_B*f_B)(z)
 &=\int_{b\Z}f(\pi(y))f(\pi(z)-\pi(y))\,dm(y)\\
 &=\int_Kf(t)f(\pi(z)-t)\,dm(t)\\
 &=w(\pi(z)).
 \end{aligned}
\]
Thus, by the cited lemma,
\begin{align*}
 \int_Kwg\,dm
 &=\nu((w\circ\tau)1_{2B})\\
 &=\nu(w\circ\tau)=\int_Kw\,dm,\\
 0&\le w(1-g),\qquad
 \int_Kw(1-g)\,dm=0.
\end{align*}
Hence $g=1$ almost everywhere on $\{f*f>0\}$.

Finally, let $H\le K$ be an open subgroup and let $q=[K:H]$.
Since $\tau(\Z)$ is dense, the finite group $K/H$ is generated by $\tau(1)+H$.
Under the isomorphism that sends $\tau(1)+H$ to $1\pmod q$,
the images of $\tau(B)$ and $X$ are both $R_q(B)$. Thus
\[
 K/H\cong\Z/q\Z,\qquad
 m(X+H)=|R_q(B)|m(H)=\frac{|R_q(B)|}{q}.
\]
This completes the proof of Lemma~\ref{lem6}.
\end{proof}

\begin{lemma}\label{lem7}
Assume the hypotheses and notation of Lemma~\ref{lem6}. Suppose that
\begin{equation}\label{eq24}
 |R_q(B)|>q\alpha+1\qquad(q\ge2).
\end{equation}
Then there exists a measurable set $F\subseteq K$ such that
\[
 f=1_F\quad\text{a.e.},\qquad m(F)=\alpha.
\]
Moreover, there exists a measurable set $F'\subseteq K$ such that
\begin{equation}\label{eq25}
 m(X)=m(F')=\alpha,\qquad m_*(X+F')=2\alpha.
\end{equation}
\end{lemma}

\begin{proof}
Let $\beta=m(\{f>0\})$. We have
\[
 \alpha=\int_{\{f>0\}}f\,dm
 \le m(\{f>0\})=\beta.
\]
Suppose that $\beta>\alpha$. Apply Griesmer \cite[Lemma~3.15]{G26}
with both functions equal to $f$, and take the intersection of the two resulting sets.
We obtain
\[
 E\subseteq\{f>0\},\qquad
 m(E)=\beta,\qquad E+E\subseteq\{f*f>0\}.
\]
By inner regularity, we may replace $E$ by a countable union of its compact subsets
without changing its measure. Then $E+E$ is also a countable union of compact sets and is measurable.
By \eqref{eq16} and \eqref{eq19},
\[
 m(E+E)\le\int_Kg\,dm\le2\alpha<2\beta.
\]
By Kneser's theorem for compact abelian groups \cite[Proposition~1.1]{G14}, the subgroup
\[
 H=\{x\in K:m((E+E)\mathbin{\triangle}(E+E+x))=0\}
\]
is open, and
\begin{equation}\label{eq26}
 E+E=E+E+H,\qquad
 m(E+E)=2m(E+H)-m(H).
\end{equation}
Since $E+E\ne\varnothing$ and $m(E+E)<1$, we have $H\ne K$.
Let $q=[K:H]\ge2$, let $C$ be the image of $E$ in $K/H$,
and write $c=|C|$ and $D=C+C$. Thus
\[
 |D|=2c-1,\qquad
 \{v\in K/H:D+v=D\}=\{0\}.
\]
Let $\delta=c-q\alpha$. By \eqref{eq26},
\begin{equation}\label{eq27}
 \begin{gathered}
 \frac cq=m(E+H)\ge\beta>\alpha,\qquad
 \frac{2c-1}{q}=m(E+E)\le2\alpha,\\
 0<\delta=c-q\alpha\le\frac12.
 \end{gathered}
\end{equation}
Since $m(\{f>0\}\setminus E)=0$, the function $f$ is zero almost everywhere outside $E+H$.
Hence
\begin{align*}
 \sum_{v\in C}\left(1-q\int_{v+H}f\,dm\right)
 &=c-q\int_{E+H}f\,dm\\
 &=c-q\int_Kf\,dm
 =c-q\alpha=\delta.
\end{align*}
Each term is nonnegative. Thus
\begin{equation}\label{eq28}
 q\int_{v+H}f\,dm\ge1-\delta>0\qquad(v\in C).
\end{equation}
By \eqref{eq17}, each of these cosets meets $X$.
Together with \eqref{eq20}, this gives
\[
 C\subseteq R_q(B).
\]
By \eqref{eq26}, the set $E+E$ is the union of all cosets
corresponding to $D$, and $g$ is equal to $1$ almost everywhere on this union.

Let $r\in R_q(B)$ and $v\in C$. Suppose that $r+v\notin D$.
Choose $b\in B$ such that $b\equiv r\pmod q$.
By \eqref{eq18} and \eqref{eq28},
\begin{align*}
 q\int_Kg\,dm
 &\ge|D|+q\int_{r+v+H}g\,dm\\
 &\ge2c-1+q\int_{v+H}f\,dm\\
 &\ge2c-1+1-\delta\\
 &=2c-\delta=2q\alpha+\delta>2q\alpha,
\end{align*}
which contradicts \eqref{eq16}. Hence
\[
 R_q(B)+C\subseteq D=C+C\subseteq R_q(B)+C.
\]
Since $D$ has trivial stabilizer, Kneser's theorem for finite abelian groups
\cite[Proposition~1.1]{G14} gives
\[
 2c-1=|R_q(B)+C|\ge|R_q(B)|+c-1.
\]
Thus
\[
 |R_q(B)|\le c=q\alpha+\delta
 \le q\alpha+\frac12<q\alpha+1,
\]
which contradicts \eqref{eq24}. Hence $\beta=\alpha$.
Let $F=\{f>0\}$. Then
\[
 m(F)=\alpha,\qquad
 \int_F(1-f)\,dm=\beta-\alpha=0.
\]
It follows that $f=1_F$ almost everywhere.

Let $G=\{g=1\}$. By \eqref{eq18}, for every $x\in X$,
\begin{equation}\label{eq29}
 1_F(z)\le1_G(x+z)
 \quad\text{for almost every }z\in K.
\end{equation}
Choose a sequence of neighborhoods $U_j$ shrinking to $0$, and choose nonnegative
continuous functions $k_j$ such that
\[
 \int_Kk_j\,dm=1,\qquad
 \operatorname{supp}k_j\subseteq U_j.
\]
For $u=1_F,1_G$, continuity of translations in $L^1(K,m)$ gives
\[
 \begin{aligned}
 \|u*k_j-u\|_1
 &\le\int_K k_j(y)\|u(\,\cdot-y)-u\|_1\,dm(y)\\
 &\le\sup_{y\in U_j}\|u(\,\cdot-y)-u\|_1
 \longrightarrow0.
 \end{aligned}
\]
Hence
\[
 \|1_F*k_j-1_F\|_1+\|1_G*k_j-1_G\|_1\longrightarrow0.
\]
Pass to a common subsequence along which both convolutions converge almost everywhere
to the respective indicator functions, and still denote it by $(k_j)$. Let
\[
 \begin{aligned}
 F'&=\{z\in K:(1_F*k_j)(z)\longrightarrow1\},\\
 G'&=\{z\in K:(1_G*k_j)(z)\longrightarrow1\}.
 \end{aligned}
\]
Each convolution is continuous, so $F'$ and $G'$ are Borel sets. Moreover,
\begin{equation}\label{eq30}
 m(F')=\alpha,\qquad
 m(G')=m(G)\le\int_Kg\,dm\le2\alpha.
\end{equation}
For each fixed $x\in X$, by \eqref{eq29}, we have, for every $z\in K$,
\begin{align*}
 (1_F*k_j)(z)
 &=\int_K1_F(y)k_j(z-y)\,dm(y)\\
 &\le\int_K1_G(x+y)k_j(z-y)\,dm(y)\\
 &=(1_G*k_j)(x+z)\le1.
\end{align*}
If $z\in F'$, letting $j\longrightarrow\infty$ gives $x+z\in G'$.
Thus
\[
 X+F'\subseteq G',\qquad m_*(X+F')\le2\alpha.
\]
By \eqref{eq17}, we also have
\[
 m(X)\ge\int_Xf\,dm=\int_Kf\,dm=\alpha.
\]

If $m_*(X+F')<m(X)+m(F')$, then Kneser's theorem for compact abelian groups gives an open subgroup
$H\le K$ such that
\[
 m_*(X+F')=m(X+H)+m(F'+H)-m(H).
\]
Since $m_*(X+F')\le2\alpha<1$, we have $q=[K:H]\ge2$.
By \eqref{eq20} and \eqref{eq30},
\begin{align*}
 2\alpha
 &\ge m_*(X+F')\\
 &=m(X+H)+m(F'+H)-\frac1q\\
 &\ge\frac{|R_q(B)|}{q}+\alpha-\frac1q.
\end{align*}
Hence $|R_q(B)|\le q\alpha+1$, again contradicting \eqref{eq24}.
Thus
\[
 2\alpha\le m(X)+m(F')\le m_*(X+F')\le2\alpha.
\]
Together with $m(F')=\alpha$, this gives \eqref{eq25}.
This completes the proof of Lemma~\ref{lem7}.
\end{proof}

\begin{lemma}\label{lem8}
Suppose that $B$ satisfies the hypotheses of Lemma~\ref{lem6}, and that
$|R_q(B)|>q\alpha+1$ for every $q\ge2$.
Then there exist an irrational number $\theta$ and a closed arc $I\subseteq\T$ of length $\alpha$
such that
\begin{equation}\label{eq31}
 B\subseteq\{n\in\N:n\theta\pmod1\in I\}.
\end{equation}
\end{lemma}

\begin{proof}
Apply Lemma~\ref{lem6}, and use its notation.
By Lemma~\ref{lem7}, there exists a measurable set $F'\subseteq K$ such that
\[
 m(X)=m(F')=\alpha>0,\qquad
 m_*(X+F')=2\alpha<1.
\]
Apply Griesmer \cite[Theorem~1.3]{G14} to $(X,F')$.

Suppose that case (P) holds. Then there exists an open subgroup $H\le K$ such that
\[
 m(X+H)=m(X)=\alpha,\qquad
 m(F'+H)=m(F')=\alpha.
\]
Here $X+H$ and $F'+H$ are formed using all elements of the original sets.
Since $X\ne\varnothing$ and $\alpha<1$, we have $H\ne K$.
Let $q=[K:H]\ge2$. By \eqref{eq20},
\[
 |R_q(B)|=q\,m(X+H)=q\alpha<q\alpha+1,
\]
a contradiction.

Suppose that case (E) holds. Then there exist measurable sets $X^+\supseteq X$ and
$F^+\supseteq F'$ such that
\[
 m_*(X^++F^+)=2\alpha
 <m(X^+)+m(F^+).
\]
Thus at least one of $m(X^+)>m(X)$ and $m(F^+)>m(F')$ holds.
By Kneser's theorem for compact abelian groups, there exists an open subgroup $H\le K$ such that
\[
 2\alpha=m(X^++H)+m(F^++H)-m(H).
\]
Since $2\alpha<1$, we have $q=[K:H]\ge2$. Thus
\begin{align*}
 2\alpha
 &=m(X^++H)+m(F^++H)-\frac1q\\
 &\ge m(X+H)+m(F')-\frac1q\\
 &=\frac{|R_q(B)|}{q}+\alpha-\frac1q.
\end{align*}
Hence $|R_q(B)|\le q\alpha+1$, a contradiction.

Suppose that case (QP) holds. Then there exist an open subgroup $H\le K$ and measurable partitions
\[
 X=X_1\cup X_0,\qquad F'=F_1\cup F_0,
\]
where $X_0,F_0\ne\varnothing$, at least one of $X_1,F_1$ is nonempty, and
\[
 \begin{gathered}
 m(X_1+H)=m(X_1),\qquad m(F_1+H)=m(F_1),\\
 X_0,F_0\text{ each lie in a coset of }H,\\
 (X_1+H)\cap X_0=(F_1+H)\cap F_0=\varnothing.
 \end{gathered}
\]
If $H=K$, then at least one of the following holds:
\[
 \begin{aligned}
 (X_1+H)\cap X_0&=X_0\ne\varnothing
 &&(X_1\ne\varnothing),\\
 (F_1+H)\cap F_0&=F_0\ne\varnothing
 &&(F_1\ne\varnothing).
 \end{aligned}
\]
This contradicts the partition conditions above. Hence $q=[K:H]\ge2$. Thus
\begin{align*}
 \frac{|R_q(B)|}{q}
 &=m(X+H)\\
 &\le m(X_1+H)+m(X_0+H)\\
 &=m(X_1)+\frac1q\\
 &\le m(X)+\frac1q=\alpha+\frac1q.
\end{align*}
Again, $|R_q(B)|\le q\alpha+1$, a contradiction.

Thus case (K) holds. There exist an open subgroup $H\le K$, a continuous surjective homomorphism
$\chi:H\longrightarrow\T$, an element $a\in K$, and a closed arc $I_0\subseteq\T$ such that
\[
 X\subseteq a+\chi^{-1}(I_0),\qquad
 m(X)=m(\chi^{-1}(I_0))=\alpha.
\]
If $q=[K:H]\ge2$, then
\[
 \begin{gathered}
 \varnothing\ne X\subseteq a+H,\qquad X+H=a+H,\\
 |R_q(B)|=q\,m(X+H)=1<q\alpha+1,
 \end{gathered}
\]
a contradiction. Hence $H=K$. Let $I=\chi(a)+I_0$. Then
\[
 X\subseteq\chi^{-1}(I).
\]
A continuous surjective homomorphism sends normalized Haar measure to normalized Haar measure. Hence
\[
 |I|=m(\chi^{-1}(I))
 =m(\chi^{-1}(I_0))=m(X)=\alpha.
\]

Choose $\theta\in\mathbb R$ such that $\theta\pmod1=\chi(\tau(1))$.
Since $\tau(\Z)$ is dense in $K$ and $\chi(K)=\T$,
\[
 \overline{\{n\theta\pmod1:n\in\Z\}}=\T.
\]
Thus $\theta$ is irrational. For $n\in B$, we have
\[
 \tau(n)\in X\subseteq\chi^{-1}(I),\qquad
 n\theta\pmod1=\chi(\tau(n))\in I.
\]
Thus \eqref{eq31} holds.
This completes the proof of Lemma~\ref{lem8}.
\end{proof}

\begin{lemma}\label{lem9}
Let $h\ge2$ be an integer, let $\theta$ be an irrational number, and let
$J\subseteq\mathbb T=\mathbb R/\mathbb Z$ be an arc of length $1/h$.
There is no constant $C_0\ge0$ such that, for all $t\in\N$ and positive integers $L$,
\begin{equation}\label{eq32}
  \bigl|\{j\in\{1,\ldots,L\}:(t+j)\theta\pmod1\in J\}\bigr|
  \ge\frac{L}{h}-C_0.
\end{equation}
\end{lemma}

\begin{proof}
Let $\mathbb Q$ denote the set of rational numbers. For a real number $x$, write $\{x\}=x-\lfloor x\rfloor$.
For $z\in\mathbb T$ and $0<\varepsilon<1$, write
\begin{align*}
  [z,z+\varepsilon)&=\{z+s\pmod1:0\le s<\varepsilon\},\\
  (z,z+\varepsilon)&=\{z+s\pmod1:0<s<\varepsilon\}.
\end{align*}

We first prove that the orbit of an irrational rotation is dense.
Let $\beta\notin\mathbb Q$, and let $m\ge2$ be an integer. Place the points
\[
  \{j\beta\}\quad(0\le j\le m)
\]
in the $m$ half-open intervals
\[
  I_\ell=\left[\frac\ell m,\frac{\ell+1}{m}\right)
  \qquad(0\le\ell\le m-1).
\]
By the pigeonhole principle, there are integers $0\le i<j\le m$ such that
\[
  \{i\beta\},\{j\beta\}\in I_\ell
\]
for some $\ell$. Let
\[
  r=j-i,\qquad
  p=\lfloor j\beta\rfloor-\lfloor i\beta\rfloor,
  \qquad
  \delta=|r\beta-p|.
\]
Then
\[
  1\le r\le m,\qquad
  r\beta-p=\{j\beta\}-\{i\beta\},\qquad
  0<\delta<\frac1m.
\]
Take $K=\lfloor1/\delta\rfloor$. Since $\delta\notin\mathbb Q$, we have
\[
  K\delta<1<(K+1)\delta,\qquad
  0<1-K\delta<\delta.
\]
We also have
\[
  \{kr\beta\pmod1:0\le k\le K\}
  =
  \begin{cases}
    \{k\delta\pmod1:0\le k\le K\},&r\beta-p>0,\\
    \{-k\delta\pmod1:0\le k\le K\},&r\beta-p<0.
  \end{cases}
\]
The gaps between consecutive points of this finite set on the circle have length
$\delta$ or $1-K\delta$. Hence the largest gap has length
\[
  \max\{\delta,1-K\delta\}=\delta<\frac1m.
\]
Let $I$ be any open arc of length $\ell>0$, and take $m$ sufficiently large that $1/m<\ell$.
If $I$ contains no point of the finite set above, then $I$ is contained in one of the gaps, and hence
\[
  \ell\le\delta<\frac1m<\ell,
\]
a contradiction. Thus
\begin{align*}
  I\cap\{kr\beta\pmod1:0\le k\le K\}&\ne\varnothing,\\
  I\cap\{n\beta\pmod1:n\in\N\}&\ne\varnothing.
\end{align*}
This proves that $\{n\beta\pmod1:n\in\N\}$ is dense in $\mathbb T$.

Suppose, for a contradiction, that there is a constant $C_0$ satisfying \eqref{eq32}.
Since $\theta\notin\mathbb Q$, we have
\[
  (n-n')\theta\notin\Z
  \qquad(n,n'\in\N,\ n\ne n').
\]
Take the half-open arc with the same endpoints as $J$,
\[
  J'=[a,a+1/h)\pmod1.
\]
The set $J\mathbin{\triangle}J'$ contains at most the two endpoints, and each endpoint occurs at most once in the orbit.
Let $C=C_0+2$. Then
\begin{align*}
  \sum_{j=1}^{L}1_{J'}((t+j)\theta)
  &\ge\sum_{j=1}^{L}1_J((t+j)\theta)-2\\
  &\ge\frac{L}{h}-C_0-2
   =\frac{L}{h}-C
  \qquad(t\in\N,\ L\ge1).
\end{align*}
From now on, we write $J$ for $J'$.

Let $E\subseteq\Z$ be a finite set, let $c,c_j\in\mathbb R$, and write
\begin{align*}
  F(z)&=c+\sum_{j\in E}c_j1_J(z+j\theta),\\
  \mathcal B_E&=
  \{a-j\theta,a+1/h-j\theta\pmod1:j\in E\}.
\end{align*}
For every $z\in\mathbb T$, since $\mathcal B_E$ is finite, we can choose
$0<\varepsilon<1$ such that
\[
  (z,z+\varepsilon)\cap\mathcal B_E=\varnothing.
\]
Since $J=[a,a+1/h)$, its indicator function takes the value $1$ at the left endpoint and $0$ at the right endpoint.
At both endpoints, these values agree with those immediately to the right. Thus
\[
  1_J(y+j\theta)=1_J(z+j\theta)
  \qquad(j\in E,\ y\in[z,z+\varepsilon)),
\]
and hence
\[
  F(y)=F(z)\qquad(y\in[z,z+\varepsilon)).
\]

For $z\in\mathbb T$ and a positive integer $L$, let
\[
  D_L(z)=\sum_{j=1}^{L}1_J(z+j\theta)-\frac{L}{h}.
\]
We have
\begin{equation}\label{eq33}
  D_L(t\theta)\ge-C\qquad(t\in\N,\ L\ge1).
\end{equation}
Fix $z\in\mathbb T$ and $L\ge1$.
By the constancy property above, we can choose $0<\varepsilon<1$ such that
\[
  D_L(y)=D_L(z)\qquad(y\in[z,z+\varepsilon)).
\]
By the density proved above, there is a $t\in\N$ such that
\[
  t\theta\pmod1\in(z,z+\varepsilon).
\]
By \eqref{eq33}, we obtain
\begin{equation}\label{eq34}
  D_L(z)=D_L(t\theta)\ge-C
  \qquad(z\in\mathbb T,\ L\ge1).
\end{equation}

The half-open arcs $J,J+1/h,\ldots,J+(h-1)/h$ are pairwise disjoint and have union $\mathbb T$. Hence
\[
  \sum_{r=0}^{h-1}1_J(y-r/h)=1
  \qquad(y\in\mathbb T).
\]
Thus
\begin{align*}
  \sum_{r=0}^{h-1}D_L(z-r/h)
  &=\sum_{j=1}^{L}\sum_{r=0}^{h-1}1_J(z+j\theta-r/h)-L\\
  &=\sum_{j=1}^{L}1-L=0.
\end{align*}
By \eqref{eq34}, we obtain
\begin{equation}\label{eq35}
  -C\le D_L(z)
  =-\sum_{r=1}^{h-1}D_L(z-r/h)
  \le(h-1)C
  \qquad(z\in\mathbb T,\ L\ge1).
\end{equation}

Write
\[
  Tz=z+\theta\pmod1,\qquad
  u(z)=h1_J(z)-1\in\Z.
\]
For $n\in\Z$, let
\[
  P_n(z)=
  \begin{cases}
    \displaystyle\sum_{j=0}^{n-1}u(T^jz),&n\ge1,\\[5pt]
    0,&n=0,\\[3pt]
    \displaystyle-\sum_{j=n}^{-1}u(T^jz),&n\le-1.
  \end{cases}
\]
For $n\ge1$, we have
\begin{align*}
  P_n(z)
  &=h\sum_{j=0}^{n-1}1_J(z+j\theta)-n
   =hD_n(T^{-1}z),\\
  P_{-n}(z)
  &=-\sum_{j=-n}^{-1}u(T^jz)
   =-\sum_{j=0}^{n-1}u(T^j(T^{-n}z))
   =-P_n(T^{-n}z).
\end{align*}
By \eqref{eq35}, we have
\[
  -hC\le P_n(z)\le h(h-1)C,
  \qquad
  -h(h-1)C\le P_{-n}(z)\le hC
  \qquad(n\ge1).
\]
Combining this with $P_0(z)=0$ and $h\ge2$, we obtain
\begin{equation}\label{eq36}
  P_n(z)\in\Z,\qquad
  |P_n(z)|\le h(h-1)C
  \qquad(z\in\mathbb T,\ n\in\Z).
\end{equation}

Empty sums are taken to be $0$. By the definition, for $n\in\Z$, we have
\begin{align*}
  P_{n+1}(z)-P_n(z)
  &=
  \begin{cases}
    \displaystyle\sum_{j=0}^{n}u(T^jz)
      -\sum_{j=0}^{n-1}u(T^jz),&n\ge0,\\[5pt]
    \displaystyle-\sum_{j=n+1}^{-1}u(T^jz)
      +\sum_{j=n}^{-1}u(T^jz),&n\le-1
  \end{cases}\\
  &=u(T^nz).
\end{align*}
Fix $m\in\Z$, and let
\[
  Q_n(z)=P_{m+n}(z)-P_m(z)-P_n(T^mz)
  \qquad(n\in\Z).
\]
Then
\[
  Q_0(z)=0,\qquad
  Q_{n+1}(z)-Q_n(z)
  =u(T^{m+n}z)-u(T^n(T^mz))=0.
\]
Thus $Q_n(z)=0$ for all $n\in\Z$, that is,
\begin{equation}\label{eq37}
  P_{m+n}(z)=P_m(z)+P_n(T^mz)
  \qquad(m,n\in\Z,\ z\in\mathbb T).
\end{equation}

Let
\[
  \mathcal S=\{P_n(z):z\in\mathbb T,\ n\in\Z\}.
\]
By \eqref{eq36}, we have
\[
  \{0\}\subseteq\mathcal S
  \subseteq\Z\cap[-h(h-1)C,h(h-1)C].
\]
Thus $\mathcal S$ is a nonempty finite set of integers. Choose $z_0\in\mathbb T$ and $n_0\in\Z$ such that
\[
  M:=\max\mathcal S=P_{n_0}(z_0).
\]
For every $z\in\mathbb T$, we have
\[
  \{0\}\subseteq\{P_n(z):n\in\Z\}\subseteq\mathcal S,
\]
so we can define
\[
  V(z)=\max_{n\in\Z}P_n(z)\in\Z,\qquad 0\le V(z)\le M.
\]
By its definition, $P_{n_0}$ is a finite linear combination of translated indicator functions and a constant function.
By the constancy property above, we can choose $0<\varepsilon_0<1$ such that
\[
  P_{n_0}(z)=P_{n_0}(z_0)=M
  \qquad(z\in[z_0,z_0+\varepsilon_0)).
\]
Let $U=(z_0,z_0+\varepsilon_0)$. Then
\[
  \varnothing\ne U\subseteq\mathbb T,\qquad
  M=P_{n_0}(z)\le V(z)\le M\qquad(z\in U).
\]
Thus
\begin{equation}\label{eq38}
  V(z)=M\qquad(z\in U).
\end{equation}

For a positive integer $q$, by \eqref{eq37} and
$\{n+q:n\in\Z\}=\Z$, we have
\begin{equation}\label{eq39}
\begin{aligned}
  V(T^qz)
  &=\max_{n\in\Z}P_n(T^qz)\\
  &=\max_{n\in\Z}\bigl(P_{n+q}(z)-P_q(z)\bigr)\\
  &=\max_{m\in\Z}P_m(z)-P_q(z)\\
  &=V(z)-P_q(z).
\end{aligned}
\end{equation}
We also have
\[
  P_q(z)=h\sum_{j=0}^{q-1}1_J(T^jz)-q\equiv-q\pmod h.
\]
Thus
\begin{equation}\label{eq40}
  V(T^qz)-V(z)=-P_q(z)\equiv q\pmod h.
\end{equation}

Since $h\theta\notin\mathbb Q$, the density proved above shows that the set
\[
  \{(hk+1)\theta\pmod1:k\in\N\}
  =\theta+\{kh\theta\pmod1:k\in\N\}
\]
is dense in $\mathbb T$. Choose $k\in\N$ such that
\[
  q=hk+1>0,\qquad
  \eta=\{q\theta\},\qquad
  0<\eta<\frac{\varepsilon_0}{2}.
\]
Take $z=z_0+\varepsilon_0/4\pmod1$. We have
\[
  0<\frac{\varepsilon_0}{4}
  <\frac{\varepsilon_0}{4}+\eta
  <\frac{3\varepsilon_0}{4}<\varepsilon_0,
\]
and
\[
  z=z_0+\frac{\varepsilon_0}{4}\in U,\qquad
  T^qz=z_0+\frac{\varepsilon_0}{4}+\eta\in U.
\]
By \eqref{eq38} and \eqref{eq40}, we obtain
\[
  0=M-M=V(T^qz)-V(z)\equiv q\equiv1\pmod h,
\]
which contradicts $h\ge2$. This completes the proof of Lemma~\ref{lem9}.
\end{proof}

\begin{proof}[Proof of Theorem~\ref{thm1}]
Suppose, for a contradiction, that there exists a minimal asymptotic basis $A\subseteq\N$ of order $h$ such that
\[
 A(x)=\frac{x}{h}+O(1).
\]
Let $\alpha=1/h$. Then
\[
 0<\alpha<\frac12,\qquad A(x)=\alpha x+O(1).
\]
By Lemma~\ref{lem1}, there exists $C>0$ such that
\[
 \bigl||A\cap I|-\alpha|I|\bigr|\le C
 \qquad(I\subseteq\N\text{ is a finite interval of integers}).
\]
Take an integer $L_0\ge0$ such that $\alpha(L_0+1)>C$. Then
\[
 |A\cap[n,n+L_0]|
 \ge\alpha(L_0+1)-C>0\qquad(n\in\N).
\]
By Lemma~\ref{lem4}, there exists $a\in A$ such that
\[
 B=A\setminus\{a\},\qquad
 R_q(B)=R_q(A)\quad(q\ge2).
\]
By Lemma~\ref{lem3} and the fact that $A$ is an asymptotic basis, we have
\begin{equation}\label{eq41}
\begin{split}
 |R_q(B)|&=|R_q(A)|>q\alpha+1,\\
 hR_q(B)&=hR_q(A)=R_q(hA)=\Z/q\Z
 \qquad(q\ge2).
\end{split}
\end{equation}
Since $A$ is minimal,
\[
 |\N\setminus hB|=\infty.
\]
Applying Lemma~\ref{lem1} with
$U=A$, $D=\{a\}$ and $V=\varnothing$, we obtain
\begin{equation}\label{eq42}
\begin{split}
 \bigl||B\cap I|-\alpha|I|\bigr|
 &=\bigl||A\cap I|-\alpha|I|-|\{a\}\cap I|\bigr|\\
 &\le\bigl||A\cap I|-\alpha|I|\bigr|+|\{a\}\cap I|\\
 &\le C+1.
\end{split}
\end{equation}
By Lemma~\ref{lem5}, we have
\[
 \dl(2B)\le2\alpha.
\]
By Lemma~\ref{lem6}, take the corresponding $K,\tau,f,g$, and let
\[
 X=\overline{\tau(B)}.
\]
By \eqref{eq41} and Lemma~\ref{lem7}, there exists a measurable set
$F'\subseteq K$ such that
\[
 m(X)=m(F')=\alpha,\qquad m_*(X+F')=2\alpha<1.
\]
By Lemma~\ref{lem8}, there exist an irrational number $\theta$ and a closed arc
$J\subseteq\T$ such that
\[
 |J|=\alpha=\frac1h,\qquad
 B\subseteq\{n\in\N:n\theta\pmod1\in J\}.
\]
Thus, for $t\in\N$ and a positive integer $L$, we have
\begin{align*}
 \bigl|\{j\in\{1,\ldots,L\}:(t+j)\theta\pmod1\in J\}\bigr|
 &\ge|B\cap[t+1,t+L]|\\
 &\ge\frac Lh-(C+1).
\end{align*}
This contradicts Lemma~\ref{lem9}.
This completes the proof of Theorem~\ref{thm1}.
\end{proof}

\section{Proof of Theorem 2}

\begin{lemma}\label{lem10}
Let $h\ge3$, and let $(b_j)_{j\ge1}$ be a sequence of positive integers such that
\[
\begin{gathered}
 b_{j+1}>(2h-1)b_j\quad(j\ge1),\\
 b_{2j-1}\equiv0\pmod h,\qquad b_{2j}\equiv1\pmod h\quad(j\ge1).
\end{gathered}
\]
Write
\[
 E=\{b_j:j\ge1\},\qquad
 E_0=\{b_{2j-1}:j\ge1\},\qquad E_1=\{b_{2j}:j\ge1\}.
\]
Then there exists a set $D\subseteq h\N\setminus E_0$ such that
\begin{equation}\label{eq43}
 A=(h\N\setminus D)\cup E_1
\end{equation}
is a minimal asymptotic basis of order $h$, and
\begin{equation}\label{eq44}
 0\le D(x)\le2E(x)^{h-1}\qquad(x\text{ sufficiently large}),
\end{equation}
\begin{equation}\label{eq45}
 A(x)=\left\lfloor\frac{x}{h}\right\rfloor+1+E_1(x)-D(x)
 \qquad(x\ge0).
\end{equation}
\end{lemma}

\begin{proof}
Let $C=h\N\setminus E_0$. Then
\[
 E=E_0\cup E_1,\qquad |E_0|=|E_1|=\infty,\qquad
 E_0\subseteq h\N,\qquad E_1\cap h\N=\varnothing.
\]
The proof of \Erdos\ and Nathanson \cite[Theorem~2]{EN} verifies the
hypotheses of their Theorem~1 for $B=E$ and the above set $C$.
Hence there exists $C'\subseteq C$ such that
\[
 A=E\cup C'
\]
is a minimal asymptotic basis of order $h$, and, for $D=C\setminus C'$, we have
\[
 0\le D(x)\le2E(x)^{h-1}
 \qquad(x\text{ sufficiently large}).
\]
In the cited construction,
\[
 D=\bigcup_{k\ge1}F_k,\qquad
 F_k\subseteq(\delta w_k,w_k]\cap\N,\qquad
 \delta=\frac1{h+1},\qquad w_k\ge1.
\]
Thus
\begin{gather*}
 0\notin D,\qquad 0\notin E,\\
 D(x)=|D\cap[1,x]|,\qquad E(x)=|E\cap[1,x]|,
\end{gather*}
so \eqref{eq44} also holds with the counting convention used in this paper.

Since $D\subseteq C=h\N\setminus E_0$, we have
\begin{align*}
 A
 &=E_0\cup E_1\cup(C\setminus D)\\
 &=E_0\cup E_1\cup\bigl((h\N\setminus E_0)\setminus D\bigr)\\
 &=(h\N\setminus D)\cup E_1.
\end{align*}
Applying Lemma~\ref{lem1} with
$U=h\N$ and $V=E_1$, we obtain
\[
\begin{split}
 A(x)
 &=|h\N\cap[0,x]|-D(x)+E_1(x)\\
 &=\left\lfloor\frac{x}{h}\right\rfloor+1+E_1(x)-D(x).
\end{split}
\]
This completes the proof of Lemma~\ref{lem10}.
\end{proof}

\begin{proof}[Proof of Theorem~\ref{thm2}]
Let
\[
 \eta(x)=\min\{\omega(x),\sqrt{x}\}\qquad(x\ge1).
\]
Since $\eta(x)\to\infty$, for each positive integer $j$, choose $T_j\ge1$ such that
\begin{equation}\label{eq46}
 \eta(x)\ge1+j+2j^{h-1}\qquad(x\ge T_j).
\end{equation}
Let
\[
 \rho_j=
 \begin{cases}
 0,&j\text{ is odd},\\
 1,&j\text{ is even},
 \end{cases}
 \qquad
 b_1=h\left\lceil\frac{T_1}{h}\right\rceil.
\]
Once $b_j$ has been chosen, let
\[
 b_{j+1}
 =h\left\lceil
 \frac{\max\{T_{j+1},(2h-1)b_j+1\}}{h}
 \right\rceil+\rho_{j+1}.
\]
Then
\begin{equation}\label{eq47}
\begin{gathered}
 b_j\ge T_j\ge1,\qquad b_{j+1}>(2h-1)b_j\quad(j\ge1),\\
 b_{2j-1}\equiv0\pmod h,\qquad
 b_{2j}\equiv1\pmod h\quad(j\ge1).
\end{gathered}
\end{equation}
Let
\[
 E=\{b_j:j\ge1\},\qquad
 E_0=\{b_{2j-1}:j\ge1\},\qquad E_1=\{b_{2j}:j\ge1\}.
\]
By Lemma~\ref{lem10}, there exist a minimal asymptotic basis $A_\omega$ of order $h$ and a set
$D\subseteq h\N\setminus E_0$ such that
\[
 A_\omega(x)=\left\lfloor\frac{x}{h}\right\rfloor+1+E_1(x)-D(x),
 \qquad D(x)\le2E(x)^{h-1}\quad(x\text{ sufficiently large}).
\]
Since
\[
 0<\left\lfloor\frac{x}{h}\right\rfloor+1-\frac{x}{h}\le1,
 \qquad E_1(x)\le E(x),
\]
it follows from \eqref{eq44} that, for all sufficiently large $x$,
\begin{equation}\label{eq48}
\begin{split}
 \left|A_\omega(x)-\frac{x}{h}\right|
 &\le\left|\left\lfloor\frac{x}{h}\right\rfloor+1-\frac{x}{h}\right|
       +E_1(x)+D(x)\\
 &\le1+E_1(x)+D(x)\\
 &\le1+E(x)+2E(x)^{h-1}.
\end{split}
\end{equation}
By \eqref{eq47},
\[
 b_j>(2h-1)^{j-1}b_1\qquad(j\ge2),\qquad
 b_j\longrightarrow\infty.
\]
Thus, for all sufficiently large $x$, there is a $j\ge1$ such that
\[
 b_j\le x<b_{j+1}.
\]
Then
\[
 E(x)=j,\qquad x\ge b_j\ge T_j.
\]
By \eqref{eq46} and \eqref{eq48}, we obtain
\begin{align*}
 \left|A_\omega(x)-\frac{x}{h}\right|
 &\le1+j+2j^{h-1}\\
 &\le\eta(x)\\
 &\le\omega(x).
\end{align*}
We also have
\[
 \left|\frac{A_\omega(x)}x-\frac1h\right|
 \le\frac{\eta(x)}x
 \le\frac1{\sqrt{x}}\longrightarrow0.
\]
Hence $A_\omega(x)\sim x/h$. This completes the proof of Theorem~\ref{thm2}.
\end{proof}

\section*{Acknowledgements}
The first author is supported by the National Natural Science Foundation of China (Grant No.
12301003), the Anhui Provincial Natural Science Foundation (Grant No. 2308085QA02) and
the University Natural Science Research Project of Anhui Province (Grant No. 2022AH050171).
The third author was supported in part by the National Key Research and Development Program of China (Grant No. 2021YFA1000700).

\clearpage
\medskip
{\small
\noindent\textsc{(Shi-Qiang Chen) School of Mathematics and Statistics, Anhui Normal University, Wuhu 241002, People's Republic of China}

\noindent\hspace*{2em}\textit{Email address:}\quad csq20180327@163.com

\medskip
\noindent\textsc{(Yuchen Ding) School of Mathematics, Yangzhou University, Yangzhou 225002, People's Republic of China, and Alfr\'ed R\'enyi Institute of Mathematics, Budapest, Pf. 127, H-1364 Hungary}

\noindent\hspace*{2em}\textit{Email address:}\quad ycding@yzu.edu.cn

\medskip
\noindent\textsc{(Yu Zhang) School of Mathematics and Statistics, Huaiyin Normal University, Huai'an, Jiangsu 223300, People's Republic of China}

\noindent\hspace*{2em}\textit{Email address:}\quad yzhang@hytc.edu.cn
}

\end{document}